\documentclass[hidelinks]{siamart251216}

\usepackage[T1]{fontenc}
\usepackage{amsmath,amssymb,mathtools,bm,stmaryrd}
\usepackage{microtype}
\usepackage{booktabs,graphicx}
\usepackage{placeins}
\usepackage{needspace}
\usepackage{xcolor}
\usepackage{tikz}
\allowdisplaybreaks
\newsiamremark{remark}{Remark}

\newcommand{\Th}{\mathcal T_h}
\newcommand{\Eh}{\mathcal E_h^\circ}
\newcommand{\Ehbd}{\mathcal E_h^\partial}
\newcommand{\Vh}{V_h}
\newcommand{\Vhdiv}{V_{h,\mathrm{div}}}
\newcommand{\Wh}{W_h}
\newcommand{\Qh}{Q_h}
\newcommand{\dd}{\,\mathrm d}
\newcommand{\Div}{\operatorname{div}}
\newcommand{\tr}{\operatorname{tr}}
\newcommand{\sym}{\operatorname{sym}}
\newcommand{\sign}{\operatorname{sign}}
\newcommand{\jump}[1]{\llbracket #1\rrbracket}
\newcommand{\avg}[1]{\{\!\{#1\}\!\}}
\colorlet{revision}{black}
\DeclareRobustCommand{\rev}[1]{\textcolor{revision}{#1}}
\newenvironment{revision}{\begingroup\color{revision}}{\endgroup}
\headers{Energy-Neutral Stabilization for Viscoelastic Flow}{Haochen Li and Shuonan Wu}
\title{Energy-Neutral Stabilization of Deformation Transport
for Viscoelastic Flow\thanks{\textbf{Funding:} This work was supported in part
by the National Natural Science Foundation of China (Grants No.~12571383
and No.~12288101).}}
\author{Haochen Li\thanks{School of Mathematical Sciences, Peking University,
Beijing 100871, China (\email{2401110047@stu.pku.edu.cn} (H.~Li),
\email{snwu@math.pku.edu.cn} (S.~Wu)).}
\and Shuonan Wu\footnotemark[2]}
\hypersetup{pdftitle={Energy-Neutral Stabilization of Deformation Transport for Viscoelastic Flow},
  pdfauthor={Haochen Li and Shuonan Wu},
  pdfsubject={Oldroyd--B finite element manuscript, v1.6},
  pdfkeywords={Oldroyd-B, viscoelastic flow, energy-neutral stabilization}}

\begin{document}
\maketitle

\begin{abstract}
We develop a finite element method for the Oldroyd--B
equations based on an energy-conserving discretization of the ideal
incompressible system.
\rev{The method evolves a deformation factor of the conformation
tensor, which determines the polymeric stress. A single transformation
of test functions transfers two stabilizations for conformation transport
to the factor equation. Conformation upwinding acts on
interelement jumps of the conformation tensor, while log-determinant
diffusion regularizes a natural material invariant of the ideal system.
Both terms are \emph{energy-neutral} in the sense that neither
contributes to the discrete elastic-energy balance.}
These constructions illustrate how transport structure can guide
stabilization design for multiphysics systems with advected fields.
We combine these stabilizations with centered velocity--deformation
coupling and the energy-conserving velocity upwinding of Natale and
Cotter [\emph{IMA J. Numer. Anal.}, 38 (2018), pp.~1388--1419].
The resulting fully discrete ideal scheme conserves total energy
exactly for unforced periodic flow.
The ideal scheme is extended to the full Oldroyd--B system by
incorporating solvent viscosity and treating the relaxation of the
conformation tensor through Strang splitting.
Numerical experiments demonstrate spatial accuracy and the
effectiveness of the stabilizations for both the ideal and full systems.
\end{abstract}


\section{Introduction}
\label{sec:introduction}

In many multiphysics systems, constitutive fields are transported
by a fluid and feed back on its motion through stresses. Viscoelastic
flow provides a typical example, in which polymer deformation stores
elastic energy and generates stresses that affect the fluid motion. A standard
model for this coupling in dilute polymer solutions is the Oldroyd--B
system \cite{Oldroyd1950,AlvesOliveiraPinho2021}. On
$\Omega\subset\mathbb R^d$ ($d=2,3$),  let $\bm{u}$, $p$, and
$\bm{A}$ denote the velocity, pressure, and symmetric positive-definite
conformation tensor. The tensor $\bm{A}$ describes polymer stretching
and orientation. The incompressible Oldroyd--B equations read
\begin{subequations}\label{eq:ob-A}
\begin{align}
 \rho\bigl(\partial_t\bm{u}+(\bm{u}\cdot\nabla)\bm{u}\bigr)
 +\nabla p-\nu_s\Delta\bm{u}-\kappa\Div\bm{A}&=\bm{f},
 \label{eq:ob-momentum}\\
 \Div\bm{u}&=0,\\
 \partial_t\bm{A}+(\bm{u}\cdot\nabla)\bm{A}
 -(\nabla\bm{u})\bm{A}-\bm{A}(\nabla\bm{u})^{\mathsf T}
 &=-\lambda^{-1}(\bm{A}-\bm{I}).\label{eq:ob-conformation}
\end{align}
\end{subequations}
Here $\rho>0$ is the density, $\nu_s\geq0$ the solvent viscosity,
$\kappa>0$ the elastic modulus, $\lambda>0$ the relaxation time,
and $\bm{I}$ the identity matrix.
The prescribed body force is $\bm{f}$.
The polymeric stress is
$\kappa(\bm{A}-\bm{I})$.

Advection and stretching can generate sharp conformation gradients,
while loss of positive definiteness in the discrete conformation tensor
has long been associated with numerical breakdown at high Weissenberg
numbers \cite{Baaijens1998,AlvesOliveiraPinho2021,OwensPhillips2002}.
Stabilized mixed finite element methods address constitutive advection
and the stability of the discrete velocity--stress coupling to control
numerical oscillations and improve robustness
\cite{MarchalCrochet1987,GuenetteFortin1995,BonitoBurman2008,CastilloCodina2017,VenkatesanGanesan2017}.
To preserve positive definiteness during constitutive transport,
Eulerian--Lagrangian and semi-Lagrangian schemes exploit the tensorial
Lie-derivative structure of the constitutive equation
\cite{AshbyPryer2025,LeeXu2006,Petera2002,LeeXuZhang2011}.
Log-conformation methods address both positivity and numerical robustness
through a change of variable, evolving the matrix logarithm instead of
the conformation tensor
\cite{FattalKupferman2004,HulsenFattalKupferman2005,KnechtgesBehrElgeti2014,WittschieberDemkowiczBehr2022}.
Deformation-based formulations provide an alternative representation
of positive-definite conformation tensors through
$\bm{A} =\bm{F}\bm{F}^{\mathsf T}$, with the factor $\bm{F}$ evolved
directly \cite{PerrottiWalkingtonWang2017,CarrozzaHulsenHutterAnderson2019}.
Recent numerical studies have demonstrated the high accuracy and strong
numerical stability of these formulations
\cite{HulsenSpanjaardsAnderson2021,JaenssonHulsen2024}.

Continuous energy laws provide a priori bounds on the coupled velocity
and constitutive fields, making their discrete counterparts important
for the design and stability of numerical schemes.
Discrete free-energy estimates have been established for piecewise
constant and piecewise linear approximations of the conformation tensor
\cite{BoyavalLelievreMangoubi2009,BarrettBoyaval2011}.
Factor-based approximations exploit the quadratic elastic-energy
structure to derive discrete energy estimates, with stabilization terms
introducing numerical dissipation into the discrete energy balance
\cite{PerrottiWalkingtonWang2017,LozinskiOwens2003}.
In this work, we focus on stabilizing constitutive transport while
exactly preserving the kinetic--elastic energy exchange.

The Oldroyd--B equations combine conservative transport and elastic
coupling with solvent viscosity and polymer relaxation. We first consider
the ideal limit $\nu_s=0$ and $\lambda^{-1}=0$ at fixed $\kappa$.
The resulting system has the same structure as incompressible Hookean
elastodynamics \cite{LinLiuZhang2005,HuHynd2013}. For smooth, unforced
periodic solutions, the ideal system conserves total kinetic--elastic
energy. We use the deformation-factor formulation, in which this
energy takes the quadratic form
\begin{equation}\label{eq:energy}
 E(\bm{u},\bm{F})
 :=\frac12\int_\Omega
       \bigl(\rho|\bm{u}|^2+\kappa|\bm{F}|^2\bigr)\dd x,
\end{equation}
where $|\bm{F}|$ denotes the Frobenius norm. To stabilize
constitutive transport while preserving the kinetic--elastic power
exchange, we adopt \emph{energy neutrality} as a design principle:
each stabilization term must vanish when the factor
equation is tested with the deformation factor $\bm F$ itself.

To achieve energy neutrality, our key idea is to construct
stabilizations for the conformation equation and transfer them to
the factor equation. The transfer relies on a change of test functions
derived from the relation between the rates of $\bm A$ and $\bm F$.
When the factor equation is tested with $\bm F$ itself, the
corresponding conformation test is the constant tensor $\bm I/2$.
Hence, it suffices to construct stabilizations that vanish for
constant conformation tests. We propose two such stabilizations.

\begin{enumerate}
\item \emph{Conformation upwinding (CU).}
We derive CU from the jump term in the standard discontinuous Galerkin
(DG) upwind flux \cite{CockburnShu2001} for the conformation
tensor $\bm A$.

\item \emph{Log-determinant diffusion (LD).}
We apply standard elementwise artificial diffusion with a residual-based
coefficient to the logarithmic volume
$q:=\tfrac12\log\det\bm A$.
We further show that among materially conserved scalar functions of
$\bm F$ in the ideal system, only affine functions of $q$ satisfy
the criterion for energy neutrality.
\end{enumerate}
\noindent
These constructions illustrate how the transport structure
of constitutive quantities can guide energy-neutral stabilization for
multiphysics systems with advected fields.

\rev{We use an exactly divergence-free $H(\Div)$-conforming finite
element space for the velocity and a discontinuous piecewise polynomial
space for the deformation factor.}
Deformation transport and elastic stress are discretized using
matched centered forms.
Velocity transport is discretized using the energy-conserving upwind
method of Natale and Cotter \cite{NataleCotter2017}.
With CU, LD, and the second-order implicit midpoint rule, the
fully discrete ideal scheme conserves total energy exactly for
unforced periodic flow.

For the full system, we include solvent viscosity in the midpoint step
and use Strang splitting \cite{Strang1968} for the relaxation of
the conformation tensor.
Under pure relaxation, $\bm A$ approaches $\bm I$, whereas a directly
relaxed factor $\bm F$ may approach a spatially varying rotation field.
This observation provides a complementary rationale for the
reinitialization of $\bm F$ in
\cite{CarrozzaHulsenHutterAnderson2019,JaenssonHulsen2024}.
We advance $\bm F$ directly during transport, while each relaxation
half-step consists of an exact update of $\bm A$ followed by the
$L^2$ projection of its principal square root onto the discrete factor
space.

Numerical experiments assess spatial accuracy for the ideal and full
systems, examine energy exchange and determinant evolution in ideal
flow, and test the method on the benchmark problem of flow
past a confined cylinder \cite{ClausPhillips2013}.
Comparisons with either stabilization
omitted examine the complementary roles of CU and LD in numerical
robustness.

The remainder of this paper is organized as follows.
Section~\ref{sec:model} derives the factor formulation and its
structural identities. Sections~\ref{sec:spatial}
and~\ref{sec:stabilization} give the spatial discretization and
stabilization. Section~\ref{sec:time} treats time discretization and the
full-system extension. Numerical experiments and conclusions follow
in Sections~\ref{sec:numerics} and~\ref{sec:conclusions}.
Boundary terms are specified in Appendix~\ref{app:boundary}.
\section{Deformation-factor formulation and energy structure}
\label{sec:model}

In this section, we derive the deformation-factor formulation
of the Oldroyd--B equations and identify two structural properties
of the ideal system that guide the design of our numerical method.
These are the material conservation of the logarithmic volume and
the cancellation of kinetic and elastic power contributions.
Throughout this section, we assume periodic boundary conditions
and zero external forcing.

\subsection{Factor formulation and transport identities}
\label{sec:factor-transport}

Since the conformation tensor $\bm A$ is symmetric positive definite,
it admits a factorization $\bm A=\bm F\bm F^{\mathsf T}$ with
$\det\bm F>0$. This factorization is not unique, and the conformation
equation \eqref{eq:ob-conformation} does not fully determine the
evolution of $\bm F$.

Let $D_t:=\partial_t+\bm u\cdot\nabla$ denote the material derivative.
We use $(\nabla\bm v)_{ij}:=\partial_j v_i$ for any vector field $\bm v$ and take the divergence
of a tensor rowwise. Substituting $\bm A=\bm F\bm F^{\mathsf T}$ into
\eqref{eq:ob-conformation} and applying the product rule gives
\[
 \bigl(D_t\bm F-(\nabla\bm u)\bm F\bigr)\bm F^{\mathsf T}
 +\bm F\bigl(D_t\bm F-(\nabla\bm u)\bm F\bigr)^{\mathsf T}
 =-\frac{1}{\lambda}\bigl(\bm F\bm F^{\mathsf T}-\bm I\bigr).
\]
\begin{revision}
After multiplication on the left by $\bm F^{-1}$ and on the right by
$\bm F^{-\mathsf T}$, the two terms on the left are transposes of
each other. The equation therefore determines only the symmetric
part of $\bm F^{-1}(D_t\bm F-(\nabla\bm u)\bm F)$. Equivalently,
\[
 \bm F^{-1}\bigl(D_t\bm F-(\nabla\bm u)\bm F\bigr)
 =-\frac{1}{2\lambda}\bigl(\bm I-(\bm F^{\mathsf T}\bm F)^{-1}\bigr)
   +\bm K,
 \qquad \bm K^{\mathsf T}=-\bm K.
\]
The freedom to choose $\bm K$ reflects the invariance of
$\bm F\bm F^{\mathsf T}$ under right multiplication of $\bm F$ by
a rotation \cite{HutterOttinger2019}. We set $\bm K=0$ to recover
the standard evolution law for the deformation gradient in the ideal
limit.
Using
$\bm F(\bm F^{\mathsf T}\bm F)^{-1}=\bm F^{-\mathsf T}$, we obtain
\end{revision}
\begin{equation}\label{eq:ob-F}
 D_t\bm F-(\nabla\bm u)\bm F
 =-\frac{1}{2\lambda}\bigl(\bm F-\bm F^{-\mathsf T}\bigr).
\end{equation}

To preserve the spatial regularity of the initial conformation tensor
$\bm A_0$, we choose its principal square root as the initial factor, i.e., 
$\bm F_0:=\bm A_0^{1/2}$.
\rev{Indeed, if $\bm A_0\in H^s(\Omega)$ for some $s>0$ and
its eigenvalues lie in a fixed interval $[m,M]\subset(0,\infty)$
almost everywhere, then $\bm F_0\in H^s(\Omega)$.} This follows from
the smoothness of the square-root map on the positive-definite cone
and standard Sobolev composition estimates
\cite[Theorem~5.2.6]{Metivier2008}.

\needspace{8\baselineskip}
Setting $\nu_s=0$ and $\lambda^{-1}=0$ at fixed $\kappa$ leads to
the ideal system
\begin{subequations}\label{eq:ideal-system}
\begin{align}
 \rho\bigl(\partial_t\bm{u}+(\bm{u}\cdot\nabla)\bm{u}\bigr)
 +\nabla p-\kappa\Div(\bm{F}\bm{F}^{\mathsf T})&=0,\label{eq:ideal-u}\\*
 \Div\bm{u}&=0,\label{eq:ideal-div}\\*
 \partial_t\bm F+(\bm u\cdot\nabla)\bm F-(\nabla\bm u)\bm F
 &=0.
 \label{eq:ideal-F}
\end{align}
\end{subequations}

\rev{The logarithmic volume
\mbox{$q : = \tfrac12\log\det\bm A = \log\det\bm F$} appears in the
elastic free-energy density
\mbox{$\tfrac\kappa2(\tr\bm A-\log\det\bm A-d)$} of the Oldroyd--B
model \cite{BoyavalLelievreMangoubi2009,HuLelievre2007}.
In the ideal system,} Jacobi's formula and \eqref{eq:ideal-F} give
\begin{equation}\label{eq:q-law}
 D_tq=\tr(\bm{F}^{-1}D_t\bm{F})=\Div\bm{u}=0.
\end{equation}
Consequently, every smooth function of $q$ is materially
conserved, and its integral is constant on a periodic domain.

\subsection{Weak formulation and kinetic--elastic power exchange}
\label{sec:power}

We denote the $L^2(\Omega)$ inner product and norm by $(\cdot,\cdot)$ and
$\|\cdot\|$, respectively. For matrices, we use the Frobenius product
\rev{$\bm F:\bm G:=\tr(\bm F^{\mathsf T}\bm G)$.}
For a given velocity $\bm v$, the weak form of the advection and
stretching terms in \eqref{eq:ideal-F} is
\begin{equation}\label{eq:ell-continuous}
 \ell(\bm v;\bm F,\bm G)
 :=((\bm v\cdot\nabla)\bm F,\bm G)
   -((\nabla\bm v)\bm F,\bm G).
\end{equation}
\rev{For the elastic stress in \eqref{eq:ideal-u},
integration by parts on the periodic domain gives
$b(\bm A,\bm v):=(\bm A,\nabla\bm v)=(-\Div\bm A,\bm v)$.}
The weak formulation of \eqref{eq:ideal-system} seeks periodic fields
$\bm u$ and $\bm F$, with $\Div\bm u=0$, such that
\begin{subequations}\label{eq:ideal-weak}
\begin{align}
 \rho(\partial_t\bm{u},\bm{v})
 +\rho((\bm{u}\cdot\nabla)\bm{u},\bm{v})
 +\kappa b(\bm{A},\bm{v})&=0,\label{eq:ideal-weak-u}\\
 (\partial_t\bm{F},\bm{G})
 +\ell(\bm u;\bm F,\bm G)&=0,
 \label{eq:ideal-weak-F}
\end{align}
\end{subequations}
for periodic test fields $\bm{v}$ and $\bm{G}$ with $\Div\bm{v}=0$.

\begin{proposition}[power cancellation and energy conservation]
\label{prop:continuous-energy}
For sufficiently smooth periodic fields $\bm{F}$ and
$\bm{v}$, with $\Div\bm{v}=0$ and
$\bm{A}=\bm{F}\bm{F}^{\mathsf T}$,
\begin{equation}\label{eq:continuous-power}
 \ell(\bm v;\bm F,\bm F)+b(\bm A,\bm v)=0.
\end{equation}
Consequently, every sufficiently smooth periodic solution of
\eqref{eq:ideal-system} conserves the total energy $E$ defined in
\eqref{eq:energy},
\begin{equation}\label{eq:ideal-energy-conservation}
 \frac{\mathrm d}{\mathrm dt}E(\bm{u},\bm{F})=0.
\end{equation}
\end{proposition}
\begin{proof}
\rev{For $\bm G=\bm F$, the identity
$((\nabla\bm v)\bm F):\bm F=(\bm F\bm F^{\mathsf T}):\nabla\bm v$
shows that the stretching term in \eqref{eq:ell-continuous} equals
$-b(\bm A,\bm v)$. Hence}
\[
 \ell(\bm v;\bm F,\bm F)+b(\bm A,\bm v)
 =((\bm v\cdot\nabla)\bm F,\bm F)
 =\tfrac12\int_\Omega\bm v\cdot\nabla|\bm F|^2\dd x=0,
\]
where the last equality follows from periodicity and $\Div\bm v=0$.
Testing \eqref{eq:ideal-weak}
with $\bm{v}=\bm{u}$ and $\bm{G}=\kappa\bm{F}$ and using
$((\bm{u}\cdot\nabla)\bm{u},\bm{u})=0$ gives
\[
 \frac\rho2\frac{\mathrm d}{\mathrm dt}\|\bm{u}\|^2
 =-\kappa b(\bm{A},\bm{u}),\qquad
 \frac\kappa2\frac{\mathrm d}{\mathrm dt}\|\bm{F}\|^2
 =\kappa b(\bm{A},\bm{u}).
\]
Adding these identities gives \eqref{eq:ideal-energy-conservation}.
\end{proof}

The kinetic--elastic power cancellation persists in the full system
\eqref{eq:ob-A}.
Testing the momentum equation with $\bm u$ and \eqref{eq:ob-F} with
$\kappa\bm F$ and using $\bm A=\bm F\bm F^{\mathsf T}$ gives
\begin{equation}\label{eq:full-quadratic-energy}
 \frac{\mathrm dE}{\mathrm dt}+\nu_s\|\nabla\bm u\|^2
 +\frac{\kappa}{2\lambda}\int_\Omega(\tr\bm A-d)\dd x=0 .
\end{equation}
\section{Energy-conserving semidiscretization}
\label{sec:spatial}

We construct a spatial discretization of the periodic
ideal system by combining centered velocity--deformation coupling with
the energy-conserving upwind form of Natale and Cotter
\cite{NataleCotter2017}, and adding energy-neutral stabilization to the
factor equation. The mesh notation and discrete spaces are introduced
first.

Let $\Th$ be a shape-regular simplicial mesh of $\Omega$.
Denote the sets of all faces, interior faces, and physical boundary
faces by $\mathcal E_h$, $\Eh$, and $\Ehbd$, respectively. Periodically
paired faces are treated as interior faces, so
$\mathcal E_h=\Eh$ and $\Ehbd=\varnothing$ in this section.
For each element $K$, let $\bm n_K$ denote the outward unit
normal to $\partial K$.
For each interior face $e$, arbitrarily label the two adjacent
elements $K^+$ and $K^-$. Let $\bm{n}_e$ be the unit
normal on $e$ oriented from $K^+$ to $K^-$.
We write $\jump{\xi}:=\xi^+-\xi^-$ and
$\avg{\xi}:=(\xi^++\xi^-)/2$, where $\xi^\pm$ denote the traces
from $K^\pm$.
For a domain or face $D$, we write $(\cdot,\cdot)_D$ and
$\|\cdot\|_D$ for the $L^2(D)$ inner product and norm. We denote the
diameters of $K$ and $e$ by $h_K$ and $h_e$ and set
$h:=\max_{K\in\Th}h_K$.

For $k\ge 0$, let $\mathbb P_k(K)$ denote the polynomials of total
degree at most $k$ on $K$, and set
$\mathbb P_k(\Th):=\{z\in L^2(\Omega):z|_K\in\mathbb P_k(K)
\ \forall K\in\Th\}$.
We denote the elementwise $L^2$ projection onto $\mathbb P_k(\Th)$
by $\Pi_k$ and apply it entrywise to matrix fields.

Let $\Vh\subset H_{\mathrm{per}}(\Div;\Omega)$ be a finite element
velocity space, and define
$\Vhdiv:=\{\bm v_h\in\Vh:\Div\bm v_h=0\}$.
The divergence-free constraint can be enforced by a pressure
multiplier $p_h\in\Qh\subset L^2_0(\Omega)$ provided
$\Div\Vh\subset\Qh$
\cite{BoffiBrezziFortin2013,CockburnKanschatSchotzau2007}.
Accordingly, we work directly with $\Vhdiv$ in the formulation
and energy analysis.
For example, on affine simplicial meshes we use the periodic
$\mathrm{BDM}_k$ space for $\Vh$ and
$\Qh:=\mathbb P_{k-1}(\Th)\cap L^2_0(\Omega)$, $k\ge1$.
\rev{For the deformation factor we use the discontinuous
finite element space $\Wh:=[\mathbb P_k(\Th)]^{d\times d}$.}

\subsection{Centered deformation transport and elastic coupling}
\label{sec:centered}

Let $\bm v\in\Vh$ and $\bm F,\bm G\in\Wh$.
We first integrate the advection and stretching terms in
\eqref{eq:ell-continuous} by parts on each element $K$. Using
$((\nabla\bm v)\bm F):\bm G=\nabla\bm v:(\bm G\bm F^{\mathsf T})$,
we obtain the boundary terms
\[
 \bigl((\bm v\cdot\bm n_K)\bm F,\bm G\bigr)_{\partial K}
 -\bigl(\bm G\bm F^{\mathsf T}\bm n_K,\bm v\bigr)_{\partial K}.
\]
Since $\bm v$ has a continuous normal component, we introduce the
centered numerical traces $\widehat{\bm F}:=\avg{\bm F}$ in the first
term and $\widehat{\bm v}:=\avg{\bm v}$ in the second. Integrating
the volume terms by parts once more recovers the original differential
operators with the additional boundary terms
\[
 \bigl((\bm v\cdot\bm n_K)(\widehat{\bm F}-\bm F),\bm G\bigr)_{\partial K}
 +\bigl(\bm G\bm F^{\mathsf T}\bm n_K,\bm v-\widehat{\bm v}\bigr)_{\partial K}.
\]
Summing over all elements, we obtain the discrete transport form
\begin{equation}\label{eq:ell}
\begin{aligned}
 \ell_h(\bm v;\bm F,\bm G)
 :={}&\sum_{K\in\Th}
 \bigl((\bm v\cdot\nabla)\bm F-(\nabla\bm v)\bm F,\bm G\bigr)_K\\
 &{}-\sum_{e\in\Eh}
 \bigl((\bm v\cdot\bm n_e)\jump{\bm F},\avg{\bm G}\bigr)_e
 +\sum_{e\in\Eh}
 \bigl(\avg{\bm G\bm F^{\mathsf T}}\bm n_e,\jump{\bm v}\bigr)_e.
\end{aligned}
\end{equation}

For the elastic stress in \eqref{eq:ideal-u}, we set
$\bm A_h:=\bm F_h\bm F_h^{\mathsf T}$.
\begin{revision}
Elementwise integration by parts with the centered trace
$\avg{\bm A_h}$ gives
\begin{equation}\label{eq:stress-work}
 b_h(\bm A_h,\bm v)
 :=\sum_{K\in\Th}(\bm A_h,\nabla\bm v)_K
   -\sum_{e\in\mathcal E_h}
        (\avg{\bm A_h}\bm n_e,\jump{\bm v})_e .
\end{equation}
\end{revision}%
The two centered discretizations retain the cancellation in
\eqref{eq:continuous-power}.
\begin{proposition}[discrete power cancellation]\label{prop:stress}
For $\bm{v}_h\in\Vhdiv$ and $\bm{F}_h\in\Wh$,
\begin{equation}\label{eq:discrete-power}
 \ell_h(\bm v_h;\bm F_h,\bm F_h)+b_h(\bm A_h,\bm v_h)=0.
\end{equation}
\end{proposition}
\begin{proof}
\begin{revision}
For $\bm G_h=\bm F_h$, the volume and face terms for stretching in
\eqref{eq:ell} sum to $-b_h(\bm A_h,\bm v_h)$ by \eqref{eq:stress-work},
since $((\nabla\bm v_h)\bm F_h):\bm F_h=\bm A_h:\nabla\bm v_h$.
As $\Div\bm v_h=0$ and $\bm v_h\cdot\bm n_e$ is single-valued,
elementwise integration by parts gives
\[
 \sum_K((\bm v_h\cdot\nabla)\bm F_h,\bm F_h)_K
 =\tfrac12\sum_{e\in\Eh}(\bm v_h\cdot\bm n_e,\jump{|\bm F_h|^2})_e.
\]
Since $\tfrac12\jump{|\bm F_h|^2}=\jump{\bm F_h}:\avg{\bm F_h}$,
this cancels the advection face term in \eqref{eq:ell}.
\end{revision}
\end{proof}

\subsection{Semidiscrete scheme and energy neutrality}
\label{sec:neutral}

We discretize the momentum advection term
$((\bm u\cdot\nabla)\bm u,\bm v)$ in \eqref{eq:ideal-weak-u} using
the energy-conserving upwind form of
Natale and Cotter \cite{NataleCotter2017}. For
$\bm\beta,\bm w,\bm v\in\Vh$, let
$\widehat{\bm w}_{\bm\beta}:=\avg{\bm w}
+\tfrac12\sign(\bm\beta\cdot\bm n_e)\jump{\bm w}$, with \rev{$\sign(0):=0$}.
The corresponding discrete transport form is defined by
\begin{equation}\label{eq:cotter}
 c_h(\bm\beta;\bm w,\bm v)
 :=\sum_K(\bm w,\nabla\times(\bm\beta\times\bm v)-\bm\beta\Div\bm v)_K
 +\sum_{e\in\mathcal E_h}(\bm n_e\times\widehat{\bm w}_{\bm\beta},
                          \jump{\bm\beta\times\bm v})_e .
\end{equation}
In two dimensions, the cross products in \eqref{eq:cotter}
are defined by extending each vector to $\mathbb R^3$ with a zero third component.
Since $\bm{u}_h\times\bm{u}_h=0$ and $\Div\bm{u}_h=0$,
\begin{equation}\label{eq:cotter-power}
 c_h(\bm{u}_h;\bm{u}_h,\bm{u}_h)=0,
 \qquad\forall\,\bm{u}_h\in\Vhdiv.
\end{equation}

Let $(\bm u_h(0),\bm F_h(0))\in\Vhdiv\times\Wh$ be a given approximation
of the initial data.
With $\ell_h$, $b_h$, and $c_h$ defined in \eqref{eq:ell},
\eqref{eq:stress-work}, and \eqref{eq:cotter}, respectively, and the
stabilization $s_h$ of Section~\ref{sec:stabilization}, we seek
$(\bm u_h,\bm F_h)\in\Vhdiv\times\Wh$ such that
\begin{subequations}\label{eq:semidiscrete}
\begin{align}
 \rho(\partial_t\bm{u}_h,\bm{v}_h)
 +\rho c_h(\bm{u}_h;\bm{u}_h,\bm{v}_h)
 +\kappa b_h(\bm{A}_h,\bm{v}_h)&=0,\label{eq:semi-u}\\*
 (\partial_t\bm{F}_h,\bm{G}_h)
 +\ell_h(\bm u_h;\bm F_h,\bm G_h)
 +s_h(\bm{u}_h;\bm{F}_h,\bm{G}_h)&=0,\label{eq:semi-F}
\end{align}
\end{subequations}
for all $\bm{v}_h\in\Vhdiv$ and $\bm{G}_h\in\Wh$.

We construct $s_h$ to stabilize constitutive transport
without altering the kinetic--elastic energy balance.
For fixed $(\bm u_h,\bm F_h)$, it is linear in $\bm G_h$ and
\emph{energy-neutral}, meaning that
$s_h(\bm u_h;\bm F_h,\bm F_h)=0$.
Its explicit form is specified in \eqref{eq:combined}.

\begin{theorem}[semidiscrete energy conservation]
\label{thm:semidiscrete-energy}
If $s_h$ is energy-neutral, every solution
of the periodic semidiscrete scheme \eqref{eq:semidiscrete} conserves
the energy \eqref{eq:energy}:
\begin{equation}\label{eq:semidiscrete-energy}
 \frac{\mathrm d}{\mathrm dt}E(\bm{u}_h,\bm{F}_h)=0.
\end{equation}
\end{theorem}
\begin{proof}
Take $\bm{v}_h=\bm{u}_h$ and $\bm{G}_h=\kappa\bm{F}_h$ in
\eqref{eq:semidiscrete}. By \eqref{eq:discrete-power} and
\eqref{eq:cotter-power}, the coupling and convection terms cancel.
The only remaining spatial term is
$\kappa s_h(\bm u_h;\bm F_h,\bm F_h)$, which vanishes by
energy neutrality.
\end{proof}
\section{Energy-neutral stabilization of deformation transport}
\label{sec:stabilization}

The elastic energy depends linearly on the conformation tensor $\bm A_h$
through its trace. Consequently, any stabilization of the conformation
equation that vanishes for constant test functions preserves the
elastic-energy balance. This property is shared by many standard
stabilization techniques for transport equations. We exploit this
observation to construct energy-neutral stabilization terms for the
factor equation \eqref{eq:semi-F} through a transformation of test
functions.

\subsection{A common test transformation}
\label{sec:conformation-map}

Let $\pi(\bm F):=\bm F\bm F^{\mathsf T}$. For $\bm A=\pi(\bm F)$
and a symmetric test $\bm\Psi$, the chain rule gives
\[
 \partial_t\bm A:\bm\Psi
 =D\pi_{\bm F}[\partial_t\bm F]:\bm\Psi
 =\partial_t\bm F:(2\bm\Psi\bm F).
\]
Thus $(D\pi_{\bm F})^*\bm\Psi=2\bm\Psi\bm F$ gives a factor test
for each conformation test. To transfer a stabilization term from the
conformation equation to \eqref{eq:semi-F}, we seek a mapping in the
opposite direction, assigning a symmetric conformation test $\bm\Psi$
to each factor test $\bm G$.

\paragraph{Lifting a conformation rate}
To derive the desired test transformation, we first establish a
correspondence between the rates of $\bm A$ and $\bm F$. Given a
symmetric rate $\dot{\bm A}$, compatibility with $\bm A=\pi(\bm F)$
requires
\[
 D\pi_{\bm F}[\dot{\bm F}]
 =\dot{\bm F}\bm F^{\mathsf T}+\bm F\dot{\bm F}^{\mathsf T}
 =\dot{\bm A}.
\]
As in Section~\ref{sec:factor-transport}, this relation determines
only the symmetric part of $\bm F^{-1}\dot{\bm F}$. Setting its
skew-symmetric part to zero gives the lift
$\dot{\bm F}:=\tfrac12\dot{\bm A}\bm F^{-\mathsf T}$.
For each factor test $\bm G$, we now seek a symmetric conformation
test $\bm\Psi$ such that $\dot{\bm F}:\bm G=\dot{\bm A}:\bm\Psi$
for every symmetric $\dot{\bm A}$. Substituting the above lift and
using the symmetry of $\dot{\bm A}$ yields
\begin{equation}\label{eq:test-transfer}
 \dot{\bm F}:\bm G
 =\tfrac12\dot{\bm A}:(\bm G\bm F^{-1})
 =\dot{\bm A}:\tfrac12\sym(\bm G\bm F^{-1})\quad \Longrightarrow\quad 
 \bm\Psi:=\tfrac12\sym(\bm G\bm F^{-1}),
\end{equation}
where $\sym\bm M:=\frac12(\bm M+\bm M^{\mathsf T})$.
The transformation $\bm G\mapsto\bm\Psi$ is the adjoint of the
chosen lift and hence a left inverse of $(D\pi_{\bm F})^*$.

\paragraph{Transfer of the stabilization and energy neutrality}
Let $s_h^A(\bm u_h;\bm A_h,\bm\Psi)$ be a stabilization term for the
conformation equation, linear in the piecewise smooth symmetric test
function $\bm\Psi$. With the test transformation \eqref{eq:test-transfer}
applied pointwise on each element, $s_h^A$ induces a stabilization
term in \eqref{eq:semi-F} given by
\begin{equation}\label{eq:transfer}
 s_h(\bm u_h;\bm F_h,\bm G_h):=s_h^A(\bm u_h;\bm A_h,\bm\Psi_h),
 \qquad \bm\Psi_h:=\tfrac12\sym(\bm G_h\bm F_h^{-1}).
\end{equation}
For $\bm G_h=\bm F_h$ we have $\bm\Psi_h=\bm I/2$, so
\[
 s_h(\bm u_h;\bm F_h,\bm F_h)
 =s_h^A(\bm u_h;\bm A_h,\bm I/2)
 =\tfrac12 s_h^A(\bm u_h;\bm A_h,\bm I).
\]
Thus \eqref{eq:transfer} is energy-neutral if and only if
$s_h^A(\bm u_h;\bm A_h,\bm I)=0$. 

\subsection{Conformation upwinding}
\label{sec:cu}

The conformation tensor determines the elastic stress. To stabilize
its transport across element interfaces, we take $s_h^{\mathrm{CU},A}$ to be the
jump term arising from the standard DG upwind flux \cite{CockburnShu2001}.
Introducing a nonnegative face weight $\omega_e$ and applying
\eqref{eq:transfer}, we obtain the conformation upwinding (CU) term
\begin{equation}\label{eq:cu}
\begin{aligned}
 s_h^{\mathrm{CU}}(\bm u_h;\bm F_h,\bm G_h)
 &:=\underbrace{\tfrac12\sum\nolimits_{e\in\Eh}\int_e|\bm u_h\cdot\bm n_e|\,\omega_e
       \jump{\bm A_h}:\jump{\bm\Psi_h}\dd s}
       _{s_h^{\mathrm{CU},A}(\bm u_h;\bm A_h,\bm\Psi_h)}\\
 &=\tfrac14\sum\nolimits_{e\in\Eh}\int_e|\bm u_h\cdot\bm n_e|\,\omega_e
       \jump{\bm F_h\bm F_h^{\mathsf T}}:\jump{\bm G_h\bm F_h^{-1}}\dd s.
\end{aligned}
\end{equation}
Since $\jump{\bm I}=0$, the criterion
$s_h^{\mathrm{CU},A}(\bm u_h;\bm A_h,\bm I)=0$ of
Section~\ref{sec:conformation-map} holds for any $\omega_e$.

\paragraph{A heuristic choice of the face weight}
CU may nevertheless affect other conserved quantities.
In periodic ideal flow, \eqref{eq:q-law} implies conservation of
the integral of the logarithmic volume $q$. We seek to limit the
effect of CU on its discrete counterpart $\int_\Omega q_h\dd x$,
where \mbox{$q_h:=\tfrac12\log\det\bm A_h=\log\det\bm F_h$}.
To this end, we formally examine the contribution of CU to the rate
of change of $\int_\Omega q_h\dd x$. Since
$\frac{\mathrm d}{\mathrm dt}\int_\Omega q_h\dd x
=(\partial_t\bm F_h,\bm F_h^{-\mathsf T})$,
we take $\bm G_h=\bm F_h^{-\mathsf T}$, which gives
$\bm\Psi_h=\tfrac12\bm A_h^{-1}$ by \eqref{eq:transfer}.
It follows from \eqref{eq:cu} that
\[
 -s_h^{\mathrm{CU}}(\bm u_h;\bm F_h,\bm F_h^{-\mathsf T})
 =\tfrac14\sum_{e\in\Eh}\int_e|\bm u_h\cdot\bm n_e|\,
               \omega_e\mu_e\dd s\ge0,
\]
where
\[
 \mu_e:=-\jump{\bm A_h}:\jump{\bm A_h^{-1}}
 =\bigl|(\bm A_h^+)^{-\frac12}\jump{\bm A_h}
          (\bm A_h^-)^{-\frac12}\bigr|^2.
\]
The quantity $\mu_e$ measures the relative jump in conformation.
To retain the standard upwind strength for small relative jumps
while limiting the above contribution for large ones, we choose
\begin{equation}\label{eq:weight}
 \omega_e:=\frac{1}{1+\mu_e}.
\end{equation}
Indeed, $\omega_e\to1$ as $\mu_e\to0$, whereas $\omega_e\mu_e<1$
independently of the jump size.

\subsection{Log-determinant diffusion}
\label{sec:ld}

We seek to regularize a scalar quantity $\zeta(\bm F_h)$ by
elementwise artificial diffusion, consistently with the lifting
of conformation rates introduced in Section~\ref{sec:conformation-map}.

\paragraph{Compatibility with the test transformation}
For a scalar quantity $\zeta(\bm F_h)$, consider the standard diffusion
form $\sum_K\nu_K(\nabla\zeta(\bm F_h),\nabla\phi)_K$, where
$\nu_K\ge0$ is constant on $K$. We choose the scalar test
as the first variation $\phi:=D\zeta_{\bm F}[\bm G]$.
We call $\zeta$ \emph{compatible with the test transformation}
\eqref{eq:test-transfer} if, for each $\bm F$, $\phi$ depends on
$\bm G$ only through the corresponding conformation test $\bm\Psi$.

The logarithmic volume $q=\tfrac12\log\det\bm A=\log\det\bm F$
satisfies this requirement. Indeed, Jacobi's formula gives
$Dq_{\bm F}[\bm G]=\tr(\bm G\bm F^{-1})=2\tr\bm\Psi$.
Substituting $\phi=2\tr\bm\Psi$ into the scalar diffusion form gives
the log-determinant diffusion (LD) term for the conformation equation
\[
 s_h^{\mathrm{LD}, A}(\bm u_h;\bm A_h,\bm\Psi)
 :=\sum_{K\in\Th}\nu_K\bigl(\nabla q_h,\nabla(2\tr\bm\Psi)\bigr)_K,
\]
which satisfies the energy-neutrality criterion
$s_h^{\mathrm{LD}, A}(\bm u_h;\bm A_h,\bm I)=0$ of
Section~\ref{sec:conformation-map}.
Applying \eqref{eq:transfer} as in Section~\ref{sec:cu}, we obtain
the corresponding LD term for the factor equation
\begin{equation}\label{eq:ld}
\begin{aligned}
 s_h^{\mathrm{LD}}(\bm u_h;\bm F_h,\bm G_h)
 &:= s_h^{\mathrm{LD}, A}(\bm u_h;\bm A_h,\bm\Psi_h)\\
 &=\sum_{K\in\Th}\nu_K
       \bigl(\nabla\log\det\bm F_h,\nabla\tr(\bm G_h\bm F_h^{-1})\bigr)_K.
\end{aligned}
\end{equation}

\paragraph{Material conservation and energy neutrality}
By \eqref{eq:ideal-F}, $D_t\zeta(\bm F)=D\zeta_{\bm F}[(\nabla\bm u)\bm F]$.
Material conservation under arbitrary incompressible flows thus
requires this derivative to vanish for every trace-free velocity gradient.

\begin{lemma}[compatibility of materially conserved scalars]
\label{lem:scalar-compatibility}
Let $\zeta$ be a $C^1$ function on
$\{\bm F\in\mathbb R^{d\times d}:\det\bm F>0\}$. Suppose that
$D\zeta_{\bm F}[\bm T\bm F]=0$ for every such $\bm F$ and every
trace-free matrix $\bm T$. Then for any factor test $\bm G$ and the
corresponding conformation test $\bm\Psi$ in \eqref{eq:test-transfer},
\[
 D\zeta_{\bm F}[\bm G]
 =\tfrac{2}{d}D\zeta_{\bm F}[\bm F]\tr\bm\Psi.
\]
In particular, $\zeta$ is compatible with the test transformation
\eqref{eq:test-transfer}.
\end{lemma}
\begin{proof}
Since $2\tr\bm\Psi=\tr(\bm G\bm F^{-1})$, the matrix
$\bm T:=\bm G\bm F^{-1}-\tfrac{2}{d}(\tr\bm\Psi)\bm I$ is trace-free.
The result follows by applying $D\zeta_{\bm F}$ to
$\bm G=\bm T\bm F+\tfrac{2}{d}(\tr\bm\Psi)\bm F$.
\end{proof}

In the elementwise diffusion form, the scalar test enters only through
its gradient. To ensure energy neutrality, we therefore require the
scalar test corresponding to $\bm G=\bm F$ to be constant, i.e.,
$D\zeta_{\bm F}[\bm F]=c$ with $c$ independent of $\bm F$.
Together with material conservation, this requirement characterizes
the logarithmic volume up to an affine transformation.

\begin{corollary}[characterization of logarithmic volume]
\label{cor:log-volume}
Let $\zeta$ satisfy the assumptions of Lemma~\ref{lem:scalar-compatibility}
and let $c$ be a constant. Then $D\zeta_{\bm F}[\bm F]=c$ for all $\bm F$
if and only if
$\zeta(\bm F)=\tfrac cd\log\det\bm F+b$ for some constant $b$.
\end{corollary}
\begin{proof}
If $D\zeta_{\bm F}[\bm F]=c$, Lemma~\ref{lem:scalar-compatibility}
gives $D\zeta_{\bm F}[\bm G]=\tfrac{2c}{d}\tr\bm\Psi
=\tfrac cd Dq_{\bm F}[\bm G]$ for every $\bm G$.
Thus $\zeta-\tfrac cd q$ is constant on the connected set of matrices
with positive determinant. The converse follows from
$Dq_{\bm F}[\bm F]=d$.
\end{proof}

\paragraph{Choice of the diffusion coefficient}
The factor equation \eqref{eq:ideal-F} implies the scalar transport
law \eqref{eq:q-law}. Following the idea of residual-based artificial
viscosity \cite{GuermondPasquettiPopov2011,Nazarov2013}, we use the
residual of a scalar upwind discretization of this law to determine
$\nu_K$ in \eqref{eq:ld}.
For $z_h,\phi_h\in\mathbb P_k(\Th)$, set
$\widehat z_h:=\avg{z_h}+\tfrac12\sign(\bm u_h\cdot\bm n_e)\jump{z_h}$
on interior faces and let
\begin{equation}\label{eq:q-upwind}
 c_h^q(\bm u_h;z_h,\phi_h)
 :=-\sum_K(z_h,\bm u_h\cdot\nabla\phi_h)_K
 +\sum_{e\in\mathcal E_h}\int_e(\bm u_h\cdot\bm n_e)
          \widehat z_h\jump{\phi_h}\dd s .
\end{equation}
Since $q_h$ is generally nonpolynomial, we evaluate the residual of
the scalar upwind equation
$(\partial_t z_h,\phi_h)+c_h^q(\bm u_h;z_h,\phi_h)=0$
at $z_h:=\Pi_k q_h$. Motivated by the construction of discrete entropy
residuals \cite{GopalakrishnanSchoeberlWintersteiger2017,GuermondNazarovPopovTomas2018},
we obtain the time derivative from the factor equation \eqref{eq:semi-F},
omitting LD to avoid dependence on $\nu_K$. We compute the factor
rate $\dot{\bm F}_h^\star\in\Wh$ and, by Jacobi's formula, the
residual $r_{q,h}\in\mathbb P_k(\Th)$ from
\begin{align}
 (\dot{\bm F}_h^\star,\bm G_h)
 &:=-\ell_h(\bm u_h;\bm F_h,\bm G_h)
   -s_h^{\mathrm{CU}}(\bm u_h;\bm F_h,\bm G_h),\label{eq:aux-rate}\\
 (r_{q,h},\phi_h)
 &:=(\tr(\dot{\bm F}_h^\star\bm F_h^{-1}),\phi_h)
   +c_h^q(\bm u_h;\Pi_k q_h,\phi_h)\label{eq:residual}
\end{align}
for all $\bm G_h\in\Wh$ and $\phi_h\in\mathbb P_k(\Th)$.
Thus $r_{q,h}$ is the rate of change of $\Pi_k q_h$ induced by
\eqref{eq:aux-rate} minus the rate prescribed by scalar upwinding.
At a given state $(\bm u_h,\bm F_h)$, both equations require only
local mass matrix solves.

Following the scaling in entropy viscosity methods
\cite{GuermondPasquettiPopov2011,ZinganGuermondMorelPopov2013},
we multiply the root mean square $r_K$ of the residual by $h_K^2$
and cap the diffusivity at the first-order upwind scale.
With $a_K:=|K|^{-1}\int_K|\bm u_h|\dd x$ the mean speed on $K$
and $\gamma>0$ a dimensionless parameter, we set
\begin{equation}\label{eq:viscosity}
 r_K:=|K|^{-1/2}\|r_{q,h}\|_{L^2(K)},\qquad
 \nu_K:=\gamma\min\{h_K^2r_K,a_Kh_K\}.
\end{equation}

\subsection{Summary}
\label{sec:stabilization-summary}

In \eqref{eq:semi-F}, we combine CU \eqref{eq:cu} and LD \eqref{eq:ld}
by setting
\begin{equation}\label{eq:combined}
 s_h(\bm u_h;\bm F_h,\bm G_h)
 :=s_h^{\mathrm{CU}}(\bm u_h;\bm F_h,\bm G_h)
   +s_h^{\mathrm{LD}}(\bm u_h;\bm F_h,\bm G_h).
\end{equation}
Here $\omega_e$ and $\nu_K$ are given by \eqref{eq:weight} and \eqref{eq:viscosity},
respectively. Since both terms are energy-neutral,
Theorem~\ref{thm:semidiscrete-energy} yields conservation of the
discrete total energy.
\section{Time discretization and the full Oldroyd--B system}
\label{sec:time}

\rev{For a time step $\tau:=t^{n+1}-t^n$, we use
Strang splitting \cite{Strang1968} with two relaxation half-steps
and an implicit midpoint step for transport, elastic coupling, and
solvent viscosity.}
\begin{equation}\label{eq:composition}
 (\bm u_h^n,\bm F_h^n)
 \xrightarrow[\tau/2]{\rm relax}(\bm u_h^n,\bm F_{h,+}^n)
 \xrightarrow[\tau]{\rm midpoint}(\bm u_h^{n+1},\bm F_{h,-}^{n+1})
 \xrightarrow[\tau/2]{\rm relax}(\bm u_h^{n+1},\bm F_h^{n+1}).
\end{equation}
The factors $\bm F_{h,+}^n$ and $\bm F_{h,-}^{n+1}$ are the
input and output of the midpoint step. For $\lambda^{-1}=0$
we omit both relaxation half-steps,
including reconstruction and projection, so that
$\bm F_{h,+}^n=\bm F_h^n$ and $\bm F_{h,-}^{n+1}=\bm F_h^{n+1}$.
We give the scheme for periodic, unforced flow and
assume positive determinant wherever the factor inverse or logarithm
is evaluated. Appendix~\ref{app:boundary} gives the boundary terms
used on bounded domains.

\subsection{Relaxation half-steps}
\label{sec:relaxation}

Each relaxation half-step leaves the velocity unchanged. Starting from
$\bm A_h=\bm F_h\bm F_h^{\mathsf T}$, we integrate
$\partial_t\bm A=-\lambda^{-1}(\bm A-\bm I)$ exactly over $\tau/2$
and take the principal square root of the updated conformation tensor,
\begin{equation}\label{eq:factor-reconstruction}
 \widetilde{\bm A}:=\alpha\bm A_h+(1-\alpha)\bm I,\qquad
 \widetilde{\bm F}:=\widetilde{\bm A}^{1/2},\qquad
 \alpha:=e^{-\tau/(2\lambda)}.
\end{equation}
Denote the two reconstructions in \eqref{eq:composition} by
$\widetilde{\bm F}_+^n$ and $\widetilde{\bm F}^{n+1}$, respectively.
The elementwise $L^2$ projection onto $\Wh$ gives
$\bm F_{h,+}^n:=\Pi_k\widetilde{\bm F}_+^n$ and
$\bm F_h^{n+1}:=\Pi_k\widetilde{\bm F}^{n+1}$.

\begin{remark}[rationale for relaxing the conformation tensor]\label{rem:relaxation-variable}
Every rotation field is an equilibrium of the factor relaxation equation
$\partial_t\bm F=-\tfrac1{2\lambda}(\bm F-\bm F^{-\mathsf T})$.
Thus spatial variations in $\bm F$ may persist even as $\bm A$
approaches $\bm I$. The principal square root of $\bm A$ converges
to $\bm I$, which is represented exactly in $\Wh$.
\end{remark}

\subsection{The midpoint step}

We apply the implicit midpoint rule to \eqref{eq:semidiscrete}
with solvent viscosity included in \eqref{eq:semi-u}. For the viscous
term, we use the symmetric interior-penalty form
\cite{ArnoldBrezziCockburnMarini2002}
\begin{equation}\label{eq:sip}
\begin{aligned}
 a_h(\bm w,\bm v)
 :={}&\sum_K(\nabla\bm w,\nabla\bm v)_K
       +\sum_{e\in\Eh}\frac{\eta}{h_e}(\jump{\bm w},\jump{\bm v})_e\\
 &-\sum_{e\in\Eh}\bigl[
   (\avg{\nabla\bm w}\bm n_e,\jump{\bm v})_e+
   (\avg{\nabla\bm v}\bm n_e,\jump{\bm w})_e\bigr],
\end{aligned}
\end{equation}
where $\eta > 0$ is chosen large enough for coercivity in the broken
energy seminorm.

We evaluate all nonlinear terms, including the coefficients of CU
and LD, at the midpoint $\bar{\bm u}_h:=(\bm u_h^n+\bm u_h^{n+1})/2$,
$\bar{\bm F}_h:=(\bm F_{h,+}^n+\bm F_{h,-}^{n+1})/2$.
Given $(\bm u_h^n,\bm F_{h,+}^n)$, we seek
$(\bm u_h^{n+1},\bm F_{h,-}^{n+1})\in\Vhdiv\times\Wh$ such that
\begin{subequations}\label{eq:midpoint}
\begin{align}
 \rho\left(\frac{\bm u_h^{n+1}-\bm u_h^n}{\tau},\bm v_h\right)
 +\rho c_h(\bar{\bm u}_h;\bar{\bm u}_h,\bm v_h)
 +\kappa b_h(\bar{\bm F}_h\bar{\bm F}_h^{\mathsf T},\bm v_h)
 +\nu_s a_h(\bar{\bm u}_h,\bm v_h)&=0,\label{eq:midpoint-u}\\
 \left(\frac{\bm F_{h,-}^{n+1}-\bm F_{h,+}^n}{\tau},\bm G_h\right)
 +\ell_h(\bar{\bm u}_h;\bar{\bm F}_h,\bm G_h)
 +s_h(\bar{\bm u}_h;\bar{\bm F}_h,\bm G_h)&=0
 \label{eq:midpoint-F}
\end{align}
\end{subequations}
for all $(\bm v_h,\bm G_h)\in\Vhdiv\times\Wh$.

\subsection{Energy balance}

We derive the counterpart of \eqref{eq:full-quadratic-energy} for the
splitting scheme \eqref{eq:composition}. Write
$E^j:=E(\bm u_h^j,\bm F_h^j)$ for $j=n,n+1$, with $E$ given by
\eqref{eq:energy}. Let $\bm A_h^n$ and $\bm A_{h,-}^{n+1}$ denote the
conformation tensors at the start of the two relaxation half-steps.

\begin{theorem}[fully discrete energy balance]\label{prop:composition-energy}
For $\lambda<\infty$, we have
\begin{equation}\label{eq:composition-energy}
\begin{aligned}
 \frac{E^{n+1}-E^n}{\tau}
 &+\nu_s a_h(\bar{\bm u}_h,\bar{\bm u}_h)
 +\frac{\kappa(1-\alpha)}{\tau}
   \int_\Omega\left(\frac{\tr\bm A_h^n+\tr\bm A_{h,-}^{n+1}}{2}-d\right)\dd x\\
 &=-\frac{\kappa}{2\tau}\left(
   \|\widetilde{\bm F}_+^n-\bm F_{h,+}^n\|^2+
   \|\widetilde{\bm F}^{n+1}-\bm F_h^{n+1}\|^2\right).
\end{aligned}
\end{equation}
For $\lambda^{-1}=0$, only the first two terms remain. If also $\nu_s=0$,
then $E^{n+1}=E^n$.
\end{theorem}
\begin{proof}
Testing \eqref{eq:midpoint} with $\bar{\bm u}_h$ and $\kappa\bar{\bm F}_h$
and arguing as in the proof of Theorem~\ref{thm:semidiscrete-energy},
we obtain
\begin{equation}\label{eq:midpoint-energy}
 \frac{E(\bm u_h^{n+1},\bm F_{h,-}^{n+1})-E(\bm u_h^n,\bm F_{h,+}^n)}{\tau}
 =-\nu_s a_h(\bar{\bm u}_h,\bar{\bm u}_h).
\end{equation}
This proves the assertion for $\lambda^{-1}=0$.
For each relaxation half-step, \eqref{eq:factor-reconstruction} gives
$|\widetilde{\bm F}|^2-|\bm F_h|^2=-(1-\alpha)(\tr\bm A_h-d)$.
By orthogonality of $\Pi_k$,
\[
 \|\Pi_k\widetilde{\bm F}\|^2-\|\bm F_h\|^2
 =-(1-\alpha)\int_\Omega(\tr\bm A_h-d)\dd x
   -\|\widetilde{\bm F}-\Pi_k\widetilde{\bm F}\|^2.
\]
Adding both half-step contributions, scaled by $\kappa/(2\tau)$, to
\eqref{eq:midpoint-energy} yields \eqref{eq:composition-energy}.
\end{proof}

The three terms on the left of \eqref{eq:composition-energy} correspond
to the energy rate, viscous dissipation, and relaxation in
\eqref{eq:full-quadratic-energy}, respectively. The relaxation term
uses the mean of $\tr\bm A_h^n$ and $\tr\bm A_{h,-}^{n+1}$, with
$\kappa(1-\alpha)/\tau=\kappa/(2\lambda)+O(\tau)$ for fixed $\lambda$.
The two $L^2$ projections contribute the nonpositive terms on the right.
\section{Numerical experiments}
\label{sec:numerics}

This section presents numerical experiments to demonstrate the
accuracy and robustness of the proposed method for ideal and full
Oldroyd--B flows.

\paragraph{Numerical setup}
We use the $\mathrm{BDM}_k$--$\mathrm{DG}_{k-1}$ velocity--pressure pair
and approximate each component of the deformation factor in
$\mathrm{DG}_k$ \cite{CockburnKanschatSchotzau2007}. The LD parameter in
\eqref{eq:viscosity} is set to $\gamma=4$.
For viscous flows, we use the same penalty parameter $\eta$ for the
interior penalty and Nitsche boundary terms, with $\eta=25k^2$ in
Section~\ref{sec:full-test} and $\eta=90$ in Section~\ref{sec:cylinder}.
The nonlinear systems arising from the midpoint
discretization are solved using Newton-based iterations.

When a source tensor $\bm S_A$ is added to the
conformation equation, the same argument as in
Section~\ref{sec:factor-transport} yields
$\tfrac12\bm S_A\bm F_h^{-\mathsf T}$ as the corresponding source in
the factor equation. This source also contributes
$\tfrac12\tr(\bm A_h^{-1}\bm S_A)$ to the logarithmic-volume equation,
so this term is subtracted when computing $r_{q,h}$ in
\eqref{eq:residual}.

\subsection{Smooth periodic ideal flow}
\label{sec:ideal-test}

We consider the ideal system \eqref{eq:ideal-system} on
$\Omega=(0,2\pi)^2$ with periodic boundary conditions.
The computations use uniform triangular meshes formed by
dividing each coordinate direction into $N$ equal intervals and splitting
each resulting square along a diagonal. To assess spatial convergence,
we take $\tau=\lceil\max\{10^3,4N^{(k+1)/2}\}\rceil^{-1}$.

We set $\rho=\kappa=1$ and choose momentum and
conformation source terms so that the exact solution is
\[
 \bm u:=
 \begin{pmatrix}
  e^{-t}\sin x\cos y+0.01\\
  -e^{-t}\cos x\sin y
 \end{pmatrix},
 \qquad p:=e^{-t}\sin x\sin y,
\]
and
\begin{equation}\label{eq:mms-A}
 \bm{A}:=\bm{I}+0.1e^{-t/2}
 \begin{pmatrix}
  2\sin(x+y)&\cos(2x-y)\\
  \cos(2x-y)&\sin(x-2y)
 \end{pmatrix}.
\end{equation}

Table~\ref{tab:ideal-convergence} reports the velocity error
$e_u:=\|\bm u(T)-\bm u_h(T)\|_{L^2(\Omega)}$ and the conformation
error $e_A:=\|\bm A(T)-\bm A_h(T)\|_{L^2(\Omega)}$ at $T=1$.
For $e_A$ we use the Frobenius norm pointwise.
The results demonstrate convergence orders of approximately
$k+1$ for velocity and approximately $k+\tfrac12$ or higher for
conformation.

\begin{table}[!htbp]
\centering
\caption{$L^2(\Omega)$ errors and convergence orders for periodic ideal flow
at $T=1$ ($\gamma=4$).}
\label{tab:ideal-convergence}
\footnotesize
\setlength{\tabcolsep}{4pt}
\begin{tabular}{@{}ccrcrc@{}}
\toprule
$k$ & $N$ & \multicolumn{1}{c}{$e_u$} & Order
 & \multicolumn{1}{c}{$e_A$} & Order\\
\midrule
1 & 8 & 1.96E-1 & -- & 7.20E-1 & -- \\
1 & 16 & 5.25E-2 & 1.90 & 3.28E-1 & 1.13 \\
1 & 32 & 1.37E-2 & 1.94 & 1.26E-1 & 1.38 \\
1 & 64 & 3.55E-3 & 1.95 & 4.68E-2 & 1.43 \\
\midrule
2 & 8 & 1.50E-2 & -- & 8.89E-2 & -- \\
2 & 16 & 1.45E-3 & 3.36 & 1.02E-2 & 3.12 \\
2 & 32 & 1.66E-4 & 3.13 & 1.11E-3 & 3.20 \\
2 & 64 & 1.99E-5 & 3.06 & 1.30E-4 & 3.10 \\
\midrule
3 & 8 & 1.45E-3 & -- & 2.04E-2 & -- \\
3 & 16 & 9.75E-5 & 3.89 & 1.37E-3 & 3.90 \\
3 & 32 & 6.58E-6 & 3.89 & 7.90E-5 & 4.11 \\
3 & 64 & 4.37E-7 & 3.91 & 4.98E-6 & 3.99 \\
\bottomrule
\end{tabular}
\end{table}

\FloatBarrier
\subsection{Elastic double-shear layer}
\label{sec:shear-test}

The double-shear layer is a classical benchmark problem for the
two-dimensional incompressible Euler equations \cite{LiuShu2000}.
We extend this configuration to ideal Oldroyd--B flow by introducing
an initially undeformed elastic field.

The unforced ideal system \eqref{eq:ideal-system} is considered on the
periodic domain $\Omega=(0,2\pi)^2$, with $\rho=1$, $\kappa=1/2$,
and $\bm{F}_0=\bm{I}$. The initial velocity is
\[
 \rev{u_{0,1}:=}
 \begin{cases}
  \tanh((y-\pi/2)/\delta_s),&y\leq\pi,\\
  \tanh((3\pi/2-y)/\delta_s),&y>\pi,
 \end{cases}
 \qquad
 \rev{u_{0,2}:=0.05\sin x,\qquad \delta_s:=\pi/15.}
\]
Here $\delta_s$ is the shear-layer thickness parameter.
We use the uniform triangular meshes of Section~\ref{sec:ideal-test}
and a fixed time step $\tau=10^{-3}$ throughout this test.
For $k=1,2$ and $N=32,64$, we integrate \eqref{eq:midpoint} with
CU--LD stabilization \eqref{eq:combined} up to $T=10$.

The relative total-energy error remains below $4.6\times10^{-13}$
throughout the elastic-flow calculations, confirming the discrete
energy conservation \eqref{eq:midpoint-energy} of the method
\eqref{eq:midpoint}.

\begin{figure}[tbp]
 \centering
 \includegraphics[width=.810330224747116\textwidth]{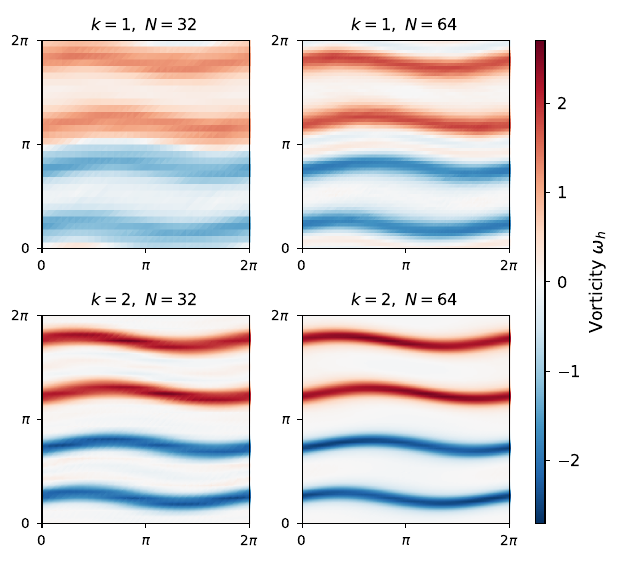}
 \caption{Elastic double-shear vorticity at $T=10$ with CU--LD.
 The displayed cases use $k=1,2$ and $N=32,64$.}
 \label{fig:ob-vorticity}
\end{figure}

Figure~\ref{fig:ob-vorticity} shows the numerical vorticity
$\omega_h:=\partial_xu_{2,h}-\partial_yu_{1,h}$ at $T=10$.
In the elastic flow, the initial shear layers split into elongated
vorticity bands that propagate across the periodic domain and repeatedly
approach and separate.
Across the tested resolutions, the method captures this banded structure
without pronounced spurious oscillations, demonstrating stable
performance.

\begin{figure}[tbp]
 \centering
 \begin{minipage}[c]{.44\textwidth}
  \includegraphics[width=\linewidth]{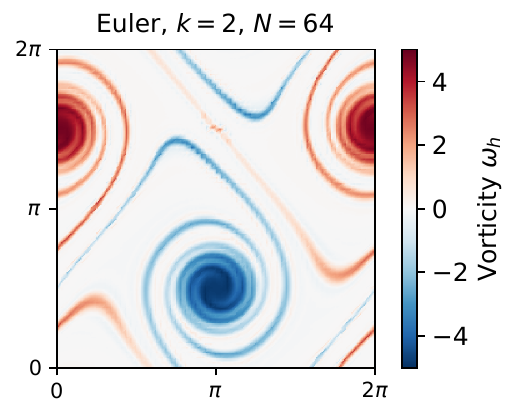}
 \end{minipage}\hfill
 \begin{minipage}[c]{.54\textwidth}
  \includegraphics[width=\linewidth]{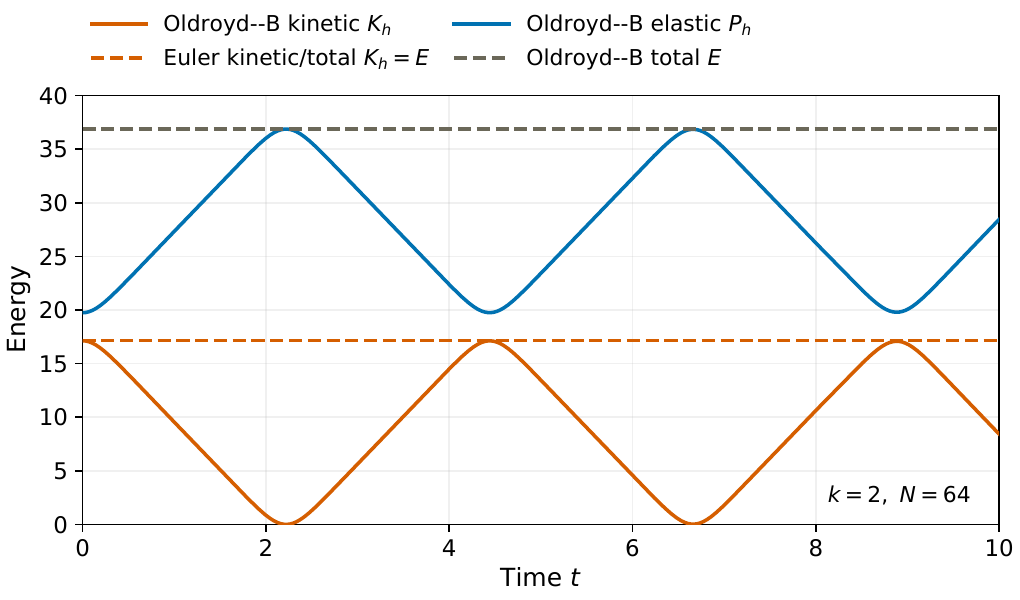}
 \end{minipage}
 \caption{Euler double-shear vorticity at $T=10$ (left)
 and energy histories for ideal Oldroyd--B and Euler flow (right), with
 $k=2$ and $N=64$. The kinetic and elastic energies are
 $K_h(t):=\tfrac{\rho}{2}\|\bm{u}_h(t)\|_{L^2(\Omega)}^2$ and
 $P_h(t):=\tfrac{\kappa}{2}\|\bm{F}_h(t)\|_{L^2(\Omega)}^2$, respectively.
 The total energy is $E=K_h+P_h$ for ideal Oldroyd--B flow and
 $E=K_h$ for Euler flow.}
 \label{fig:euler-vorticity}
\end{figure}

The wave-like evolution of the elastic flow contrasts with the pronounced
shear-layer roll-up and vortex formation in the corresponding Euler flow,
shown in Figure~\ref{fig:euler-vorticity} (left).
Figure~\ref{fig:euler-vorticity} (right) shows how
the kinetic and elastic energies in the ideal Oldroyd--B flow oscillate
as energy is exchanged between them, while their sum remains constant.
In the Euler flow, the kinetic energy is the total energy and remains
constant.

\begin{figure}[tbp]
 \centering
 \includegraphics[width=.94\textwidth]{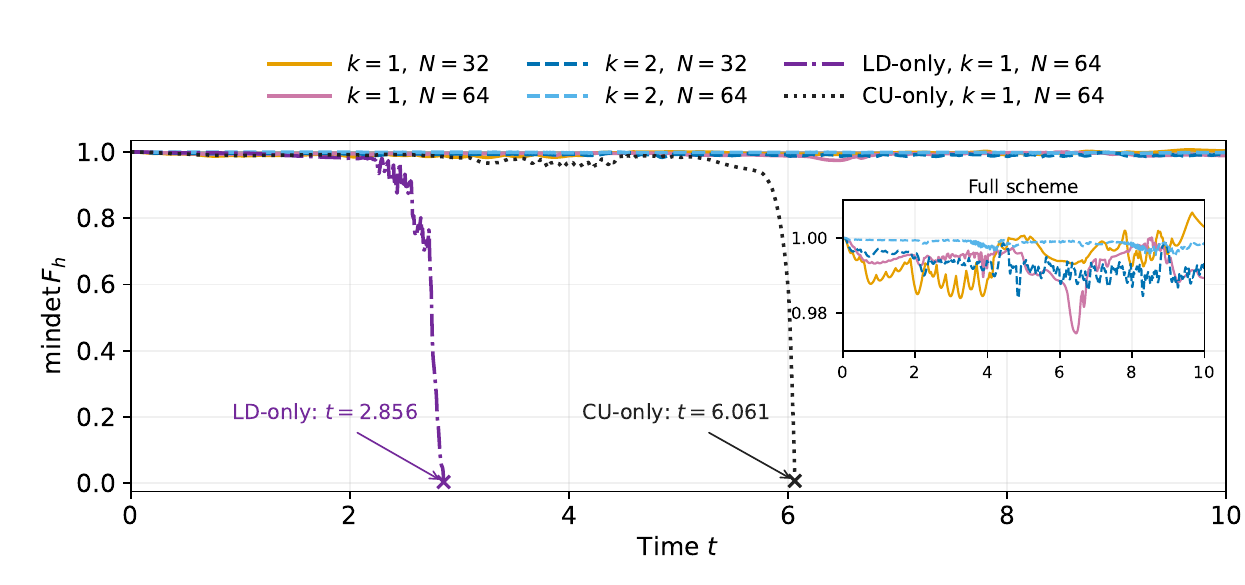}
 \caption{Minimum sampled determinant in the elastic double-shear test.
 The histories also include calculations without CU or LD at
 $k=1$, $N=64$.}
 \label{fig:min-det}
\end{figure}

\begin{figure}[tbp]
 \centering
 \includegraphics[width=.94\textwidth]{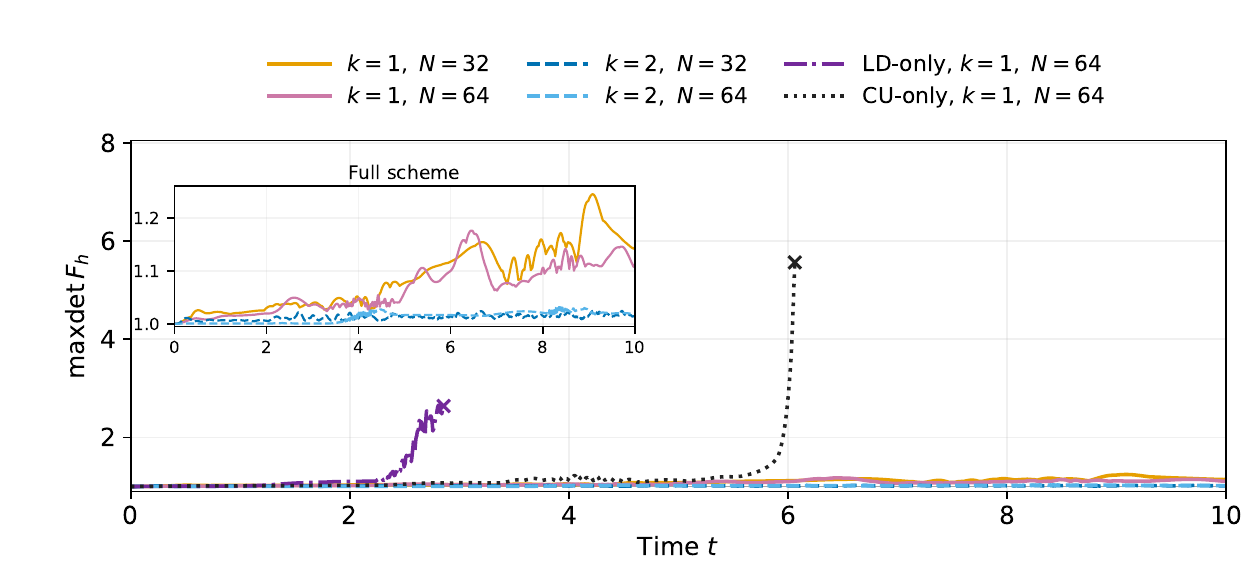}
 \caption{Maximum sampled determinant for the configurations in
 \cref{fig:min-det}.}
 \label{fig:max-det}
\end{figure}

As shown in Section~\ref{sec:factor-transport}, the factor equation
\eqref{eq:ideal-F} implies that $\log\det\bm{F}$ is conserved along
fluid trajectories. The initial condition $\det\bm{F}_0\equiv1$
therefore implies $\det\bm{F}\equiv1$ at all times, making the
determinant a sensitive diagnostic of volume-preservation errors.
To further assess robustness, Figures~\ref{fig:min-det} and
\ref{fig:max-det} show the time histories of the minimum and maximum
values of $\det\bm{F}_h$.

\Needspace{7\baselineskip}
To examine the roles of the two terms, we compare calculations omitting
either CU or LD at $k=1$, $N=64$.
In both cases, the numerical solutions exhibit severe departures
from the exact condition $\det\bm{F}\equiv1$, demonstrating that both CU and LD
are essential to the robustness of the proposed method.

\FloatBarrier
\subsection{Bounded-domain convergence test}
\label{sec:full-test}

We assess the spatial convergence of the splitting scheme
\eqref{eq:composition} on the bounded square $\Omega=(0,2\pi)^2$,
using the same mesh construction as in Section~\ref{sec:ideal-test}.
We set $\rho=\nu_s=\kappa=1$ and $\lambda\in\{0.1,1,\infty\}$.
Appropriate source terms and boundary data are chosen
to reproduce the exact solution of Section~\ref{sec:ideal-test}, with
the conformation tensor given by \eqref{eq:mms-A}.
Dirichlet boundary conditions are imposed
as described in Appendix~\ref{app:boundary}.
Table~\ref{tab:full-convergence} reports the $L^2(\Omega)$ errors
$e_u$ and $e_A$ at $T=1$, as in Section~\ref{sec:ideal-test}.

\begin{table}[!htbp]
\centering
\caption{$L^2(\Omega)$ errors and convergence orders for the full system on a bounded domain
at $T=1$ ($\gamma=4$).}
\label{tab:full-convergence}
\footnotesize
\setlength{\tabcolsep}{4pt}
\begin{tabular}{@{}cc*{3}{rc}@{}}
\toprule
& & \multicolumn{2}{c}{$\lambda=0.1$}
    & \multicolumn{2}{c}{$\lambda=1$}
    & \multicolumn{2}{c}{$\lambda=\infty$}\\
\cmidrule(lr){3-4}\cmidrule(lr){5-6}\cmidrule(lr){7-8}
$k$ & $N$ & \multicolumn{1}{c}{Error} & Order
 & \multicolumn{1}{c}{Error} & Order
 & \multicolumn{1}{c}{Error} & Order\\
\midrule
\multicolumn{8}{@{}l}{\textit{Velocity} ($e_u$)}\\
1 & 8 & 7.49E-1 & -- & 6.40E-1 & -- & 5.92E-1 & -- \\
1 & 16 & 2.70E-1 & 1.47 & 2.21E-1 & 1.53 & 2.00E-1 & 1.56 \\
1 & 32 & 7.78E-2 & 1.80 & 6.20E-2 & 1.84 & 5.53E-2 & 1.86 \\
1 & 64 & 2.03E-2 & 1.94 & 1.59E-2 & 1.96 & 1.41E-2 & 1.97 \\
\addlinespace[2pt]
2 & 8 & 4.83E-2 & -- & 3.88E-2 & -- & 3.48E-2 & -- \\
2 & 16 & 4.28E-3 & 3.50 & 3.39E-3 & 3.52 & 3.06E-3 & 3.51 \\
2 & 32 & 3.52E-4 & 3.60 & 3.01E-4 & 3.49 & 2.85E-4 & 3.42 \\
2 & 64 & 3.33E-5 & 3.40 & 3.13E-5 & 3.27 & 3.08E-5 & 3.21 \\
\addlinespace[2pt]
3 & 8 & 2.06E-3 & -- & 1.81E-3 & -- & 1.83E-3 & -- \\
3 & 16 & 9.78E-5 & 4.39 & 9.29E-5 & 4.28 & 9.52E-5 & 4.26 \\
3 & 32 & 5.01E-6 & 4.29 & 4.95E-6 & 4.23 & 5.03E-6 & 4.24 \\
3 & 64 & 2.86E-7 & 4.13 & 2.86E-7 & 4.12 & 2.88E-7 & 4.12 \\
\midrule
\multicolumn{8}{@{}l}{\textit{Conformation} ($e_A$)}\\
1 & 8 & 1.72E-1 & -- & 1.06E+0 & -- & 1.67E+0 & -- \\
1 & 16 & 7.33E-2 & 1.23 & 4.14E-1 & 1.36 & 6.43E-1 & 1.38 \\
1 & 32 & 2.76E-2 & 1.41 & 1.42E-1 & 1.55 & 2.17E-1 & 1.57 \\
1 & 64 & 1.04E-2 & 1.41 & 4.78E-2 & 1.57 & 7.20E-2 & 1.59 \\
\addlinespace[2pt]
2 & 8 & 2.71E-2 & -- & 1.59E-1 & -- & 2.62E-1 & -- \\
2 & 16 & 5.25E-3 & 2.37 & 2.62E-2 & 2.61 & 4.16E-2 & 2.65 \\
2 & 32 & 1.02E-3 & 2.37 & 4.33E-3 & 2.60 & 6.59E-3 & 2.66 \\
2 & 64 & 2.02E-4 & 2.34 & 7.35E-4 & 2.56 & 1.08E-3 & 2.61 \\
\addlinespace[2pt]
3 & 8 & 2.89E-3 & -- & 1.66E-2 & -- & 3.26E-2 & -- \\
3 & 16 & 2.62E-4 & 3.46 & 1.14E-3 & 3.87 & 2.11E-3 & 3.95 \\
3 & 32 & 2.22E-5 & 3.56 & 7.98E-5 & 3.83 & 1.31E-4 & 4.00 \\
3 & 64 & 1.89E-6 & 3.55 & 6.49E-6 & 3.62 & 9.99E-6 & 3.72 \\
\bottomrule
\end{tabular}
\end{table}

The results demonstrate convergence orders of approximately
$k+1$ for velocity and approximately $k+\tfrac12$ or higher for
conformation.

\FloatBarrier
\subsection{Flow past a confined cylinder}
\label{sec:cylinder}

\begin{figure}[!htbp]
 \centering
 \includegraphics[width=\textwidth]{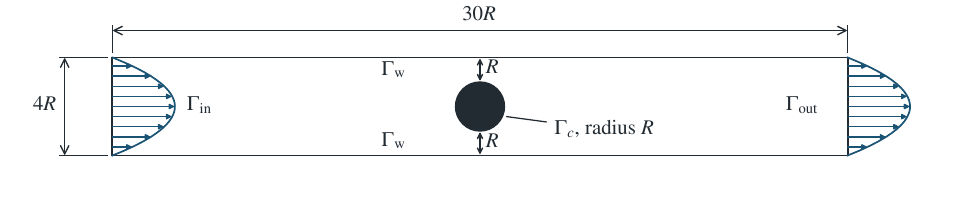}
 \caption{Computational domain.}
 \label{fig:cylinder-domain}
\end{figure}

We consider the creeping flow of an Oldroyd--B fluid past a circular cylinder of radius $R$. Figure~\ref{fig:cylinder-domain} shows the computational domain, a channel of length $30R$ and width $4R$ with the cylinder at its center.

\Needspace{6\baselineskip}
We vary the Weissenberg number $\mathrm{Wi}$ to assess the performance of the splitting scheme~\eqref{eq:composition}. At $\mathrm{Wi}=0$, the model reduces to Newtonian Stokes flow, which we discretize using the interior-penalty DG form~\eqref{eq:sip}. For $\mathrm{Wi}>0$, \rev{we use the nondimensional
creeping-flow limit of \eqref{eq:ob-A} with}
\[
 \rho=0,\qquad \nu_s=0.59,\qquad
 \lambda=\mathrm{Wi},\qquad \kappa=\frac{0.41}{\mathrm{Wi}}.
\]

On the boundaries labeled in Figure~\ref{fig:cylinder-domain},
\rev{we prescribe $\bm u=\bm g_D$ with}
\[
 \rev{\bm g_D(x,y):=}
 \begin{cases}
  \dfrac{3}{2}\left(1-\dfrac{y^2}{4}\right)\bm{e}_x,
    & \text{on }\Gamma_{\mathrm{in}}\cup\Gamma_{\mathrm{out}},\\[5pt]
  \bm{0}, & \text{on }\Gamma_{\mathrm{w}}\cup\Gamma_c,
 \end{cases}
 \qquad \bm{e}_x:=(1,0).
\]
The prescribed deformation factor is
\[
 \bm F_{\mathrm{in}}:=\bm{A}_{\mathrm{in}}^{1/2}
 \quad\text{on }\Gamma_{\mathrm{in}},\qquad
 \bm{A}_{\mathrm{in}}(y):=
 \begin{pmatrix}
  1+2\mathrm{Wi}^2s(y)^2 & \mathrm{Wi}\,s(y)\\
  \mathrm{Wi}\,s(y) & 1
 \end{pmatrix},
 \qquad s(y):=-\frac{3y}{4},
\]
where $\bm{A}_{\mathrm{in}}^{1/2}$ denotes the principal square root of the fully developed conformation tensor.

\begin{figure}[!htbp]
 \centering
 \includegraphics[width=.90\textwidth]{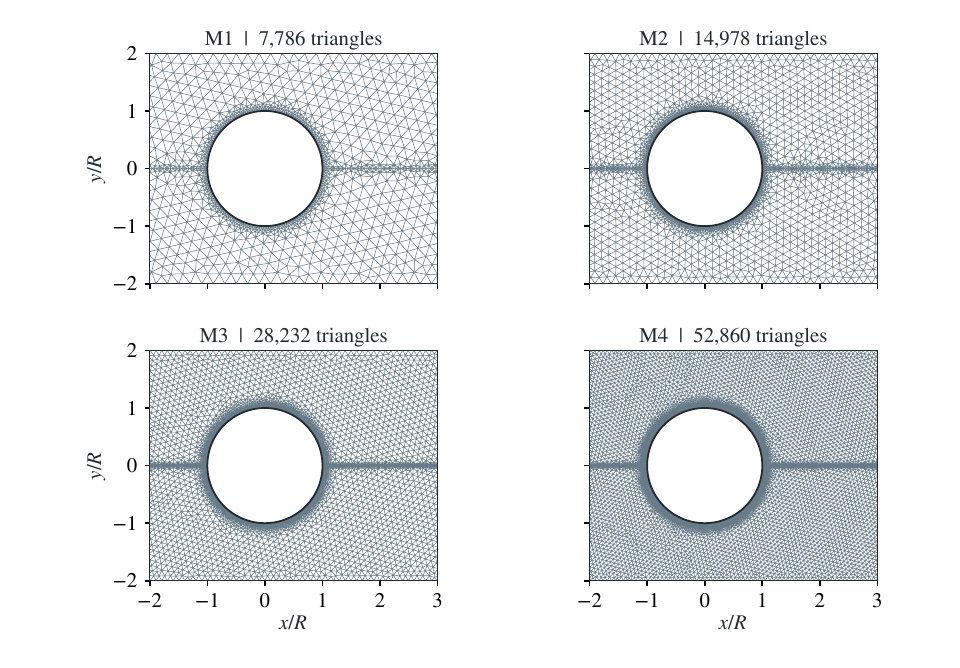}
 \caption{Meshes M1--M4 in order of increasing resolution, with local refinement near the cylinder and along the channel centerline.}
 \label{fig:cylinder-meshes}
\end{figure}

We use polynomial degree $k=2$ on all four meshes M1--M4 shown in
Figure~\ref{fig:cylinder-meshes}. The circular boundary is approximated
by cubic edges whose geometric nodes lie on the circle. We use the
contravariant Piola transformation to map the $H(\Div)$-conforming
velocity space to the curved elements.

For $\mathrm{Wi}=0.1,0.2,\ldots,0.8$, we use a fixed time step
$\tau=0.0125$. We consider the flow steady when the relative rates of
change of the end-of-step conformation tensor and the midpoint velocity,
measured in $L^2(\Omega)$, both remain below $10^{-6}$ for 40 consecutive
time steps.

To compare the steady flows at different Weissenberg numbers, we evaluate the cylinder drag coefficient, defined by
\[
 C_D:=-\int_{\Gamma_c}
 (\bm{\sigma}_h\bm{n})\cdot\bm{e}_x\dd s,
\]
where $\bm{n}$ is the outward unit normal of the fluid domain. For $\mathrm{Wi}>0$, the discrete polymer and total Cauchy stresses are
\[
 \bm\tau_{p,h}:=\kappa(\bm A_h-\bm I),\qquad
 \bm\sigma_h:=-p_h\bm I+2\nu_s\sym(\nabla\bm u_h)+\bm\tau_{p,h}.
\]

\begin{figure}[!htbp]
 \centering
 \includegraphics[width=.80\textwidth]{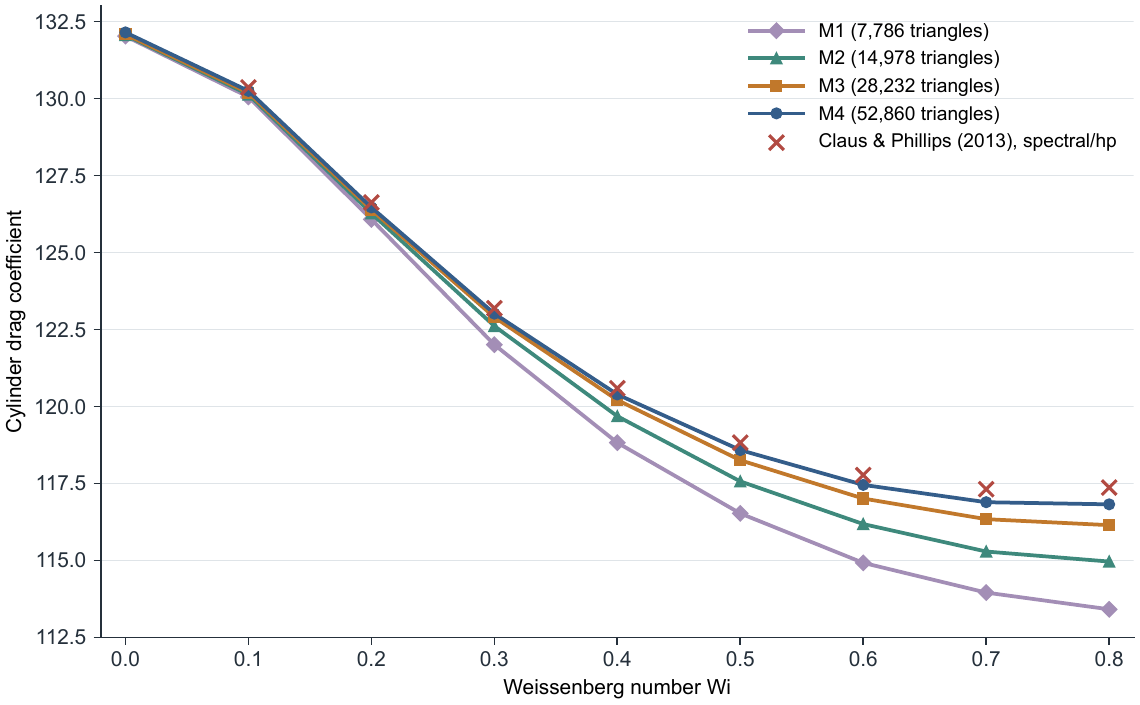}
 \caption{Steady cylinder drag coefficients on meshes
 M1--M4. Crosses indicate the spectral/$hp$ element results of Claus
 and Phillips~\cite{ClausPhillips2013}. At $\mathrm{Wi}=0.8$, their
 reported value corresponds to an apparent steady drag attained before
 the numerical solution subsequently diverges.}
 \label{fig:cylinder-drag}
\end{figure}

Figure~\ref{fig:cylinder-drag} presents the drag curves obtained on
meshes M1--M4 together with the high-accuracy reference results of Claus
and Phillips~\cite{ClausPhillips2013}, computed using a spectral/$hp$
element method. The drag coefficients show a consistent convergence trend
under mesh refinement, with the finer-mesh results moving closer to these
reference values.

\begin{figure}[!htbp]
 \centering
 \includegraphics[width=\textwidth]{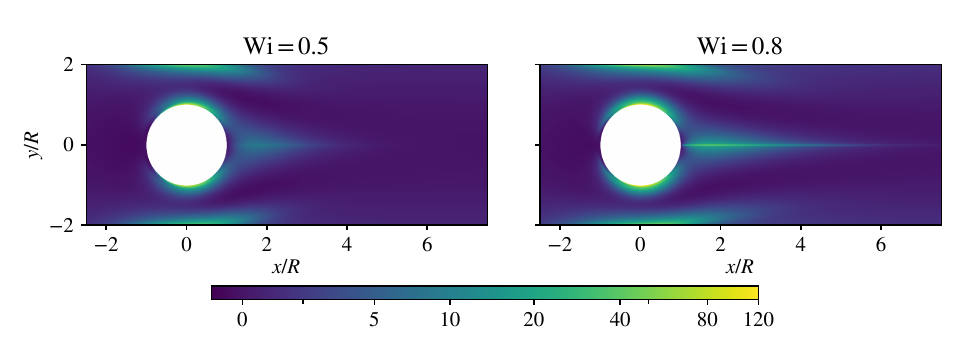}
 \caption{Steady streamwise polymer stress $(\bm\tau_{p,h})_{xx}$ on mesh M4 at $\mathrm{Wi}=0.5$ (left) and $0.8$ (right).}
 \label{fig:cylinder-stress}
\end{figure}

\FloatBarrier
\Needspace{.37\textheight}
Figure~\ref{fig:cylinder-stress} shows the steady stress fields for $\mathrm{Wi}=0.5$ and $0.8$. Stress is concentrated near the cylinder and the channel walls, with a band extending downstream along the wake centerline. This band is more pronounced and extends farther downstream at $\mathrm{Wi}=0.8$.

\FloatBarrier
\section{Conclusions}
\label{sec:conclusions}

We have developed a finite element method for the Oldroyd--B equations
that combines conformation upwinding across element interfaces with
log-determinant diffusion within elements. Both stabilizations preserve
the kinetic--elastic power exchange. The fully discrete ideal scheme
conserves total energy for unforced periodic flow.

The two stabilizations exploit different representations of the same
constitutive dynamics. We evolve the deformation factor and construct
the stabilizations in terms of the conformation tensor. The dynamic
lift from conformation rates to factor rates induces, by duality, a
transformation of test functions. Under this transformation, the
energy-neutrality condition reduces to the vanishing of the
stabilization for a constant conformation test.

The transport structure also guides the choice of the quantity to be
stabilized. For smooth scalar functions of the factor, we have shown
that material conservation under arbitrary incompressible flows
implies compatibility with the test transformation. Among such
material invariants, the energy-neutrality criterion for elementwise
diffusion singles out the logarithmic volume up to an affine
transformation.
\appendix

\section{Boundary treatment}
\label{app:boundary}
This appendix specifies the boundary treatment used for the
bounded-domain problems in Sections~\ref{sec:full-test} and~\ref{sec:cylinder}.

\subsection{Boundary conditions and discrete terms}
\label{app:boundary-terms}

We prescribe $\bm u=\bm g_D$ on $\partial\Omega$, with
$\int_{\partial\Omega}\bm g_D\cdot\bm n\dd s=0$.
The deformation factor is prescribed only on the inflow boundary
$\Gamma_{\mathrm{in}}:=\{x\in\partial\Omega:\bm g_D\cdot\bm n<0\}$,
where $\bm F=\bm F_{\mathrm{in}}$ with $\det\bm F_{\mathrm{in}}>0$.
We assume that the boundary mesh resolves $\Gamma_{\mathrm{in}}$.

\Needspace{4\baselineskip}
Let $\Vh\subset H(\Div;\Omega)$ be the discrete velocity
space on the bounded mesh. We choose $g_{n,h}$ in the discrete normal-trace
space to approximate $\bm{g}_D\cdot\bm{n}$ while satisfying
$\sign(g_{n,h})=\sign(\bm{g}_D\cdot\bm{n})$ on $\partial\Omega$ and
$\int_{\partial\Omega}g_{n,h}\dd s=0$. The normal boundary condition is
incorporated into the trial and test spaces by setting
\[
 \begin{aligned}
  \Vhdiv(g_{n,h})&:=\{\bm{w}_h\in\Vh:\Div\bm{w}_h=0,\
    \bm{w}_h\cdot\bm{n}=g_{n,h}\ \text{on }\partial\Omega\},\\
  \Vhdiv(0)&:=\{\bm{v}_h\in\Vh:\Div\bm{v}_h=0,\
    \bm{v}_h\cdot\bm{n}=0\ \text{on }\partial\Omega\}.
 \end{aligned}
\]

On the physical boundary, we take the traces for advection and
stretching in Section~\ref{sec:centered} to be
\[
 \widehat{\bm F}_h:=
 \begin{cases}
  \bm F_{\mathrm{in}}, &\text{on }\Gamma_{\mathrm{in}},\\
  \bm F_h|_{\mathrm{int}}, &\text{on }\partial\Omega\setminus\Gamma_{\mathrm{in}},
 \end{cases}
 \qquad \widehat{\bm u}_h:=\bm g_D\quad\text{on }\partial\Omega.
\]
Since $\bm u_h\cdot\bm n=g_{n,h}$, the resulting boundary contribution
to $\ell_h(\bm u_h;\bm F_h,\bm G_h)$ in \eqref{eq:ell} is
\[
 \bigl(|g_{n,h}|(\bm F_h-\bm F_{\mathrm{in}}),\bm G_h\bigr)_{\Gamma_{\mathrm{in}}}
 +(\bm G_h\bm F_h^{\mathsf T}\bm n,\bm u_h-\bm g_D)_{\partial\Omega}.
\]
The first term imposes the inflow data weakly. The second accounts
for the prescribed velocity in the stretching term.
The face sum in \eqref{eq:cu} still runs only over interior faces.

\rev{For the elastic stress in \eqref{eq:stress-work}, set
$\bm n_e:=\bm n$, $\avg{\bm A_h}:=\bm A_h$ and $\jump{\bm v}:=\bm v$
on each boundary face. This adds $-(\bm A_h\bm n,\bm v)_{\partial\Omega}$
to the volume and interior face terms of $b_h$.}
For velocity transport \eqref{eq:cotter}, set
$\jump{\bm\beta\times\bm v}:=\bm\beta\times\bm v$, with
\[
 \widehat{\bm{w}}_{\bm\beta}:=
 \begin{cases}
  \bm{g}_D,&\text{on }\Gamma_{\mathrm{in}},\\
  \bm w|_{\mathrm{int}},&
  \text{on }\partial\Omega\setminus\Gamma_{\mathrm{in}}.
 \end{cases}
\]
For the scalar upwind form \eqref{eq:q-upwind}, set
$\jump{\phi_h}:=\phi_h$ and, for $z_h=\Pi_k q_h$, take
\[
 \widehat z_h:=
 \begin{cases}
  \log\det\bm F_{\mathrm{in}},&\text{on }\Gamma_{\mathrm{in}},\\
  z_h|_{\mathrm{int}},&\text{on }\partial\Omega\setminus\Gamma_{\mathrm{in}}.
 \end{cases}
\]

\begingroup
The tangential velocity is imposed weakly by Nitsche's method. With the
notation $\bm{w}_{\mathrm t}:=(\bm{I}-\bm{n}\otimes\bm{n})\bm{w}$, the boundary
contribution to the viscous term in \eqref{eq:midpoint-u} is
\[
 \begin{aligned}
 \nu_s\sum_{e\in\Ehbd}\int_e
 \Bigl[&
  -(\nabla\overline{\bm{u}}_h\,\bm{n})\cdot\bm{v}_{h,\mathrm t} -(\nabla\bm{v}_h\,\bm{n})\cdot
   (\overline{\bm{u}}_h-\bm{g}_D)_{\mathrm t} +\frac{\eta}{h_e}
   (\overline{\bm{u}}_h-\bm{g}_D)_{\mathrm t}\cdot\bm{v}_{h,\mathrm t}
 \Bigr]\dd s.
 \end{aligned}
\]
\endgroup

\subsection{Inflow factor alignment}
\label{app:factor-alignment}

Given $\bm A_{\mathrm{in}}$ on $\Gamma_{\mathrm{in}}$, we specify the inflow
factor according to the choice of factor in Section~\ref{sec:time}.
For $\lambda^{-1}=0$, let $\bm F_{\mathrm{int}}$ denote the interior
trace of the input $\bm F_{h,+}^n=\bm F_h^n$ to the midpoint step.
Its polar decomposition gives the orthogonal
factor
\[
 \bm Q_{\mathrm{int}}
 :=\bigl(\bm F_{\mathrm{int}}
          \bm F_{\mathrm{int}}^{\mathsf T}\bigr)^{-1/2}
          \bm F_{\mathrm{int}}.
\]
\postdisplaypenalty=10000
We then set
\[
 \bm F_{\mathrm{in}}:=\bm A_{\mathrm{in}}^{1/2}\bm Q_{\mathrm{int}},
\]
avoiding a boundary mismatch caused solely by different factor
representations.
For $\lambda<\infty$, we prescribe
$\bm F_{\mathrm{in}}:=\bm A_{\mathrm{in}}^{1/2}$, in accordance with
the principal square root used in \eqref{eq:factor-reconstruction}
before projection.

\end{document}